\documentclass[12pt]{article}

\usepackage[T1]{fontenc}
\usepackage{lmodern}
\usepackage{amsmath,amssymb,amsthm}
\usepackage{microtype}
\usepackage{needspace}
\usepackage[colorlinks=true,allcolors=blue]{hyperref}

\makeatletter
\renewcommand{\section}{%
  \@startsection{section}{1}{\z@}%
    {-3.5ex \@plus -1ex \@minus -.2ex}%
    {2.3ex \@plus .2ex}%
    {\normalfont\fontfamily{cmr}\fontseries{bx}\Large\selectfont}}
\renewcommand{\subsection}{%
  \@startsection{subsection}{2}{\z@}%
    {-3.25ex \@plus -1ex \@minus -.2ex}%
    {1.5ex \@plus .2ex}%
    {\normalfont\fontfamily{cmr}\fontseries{bx}\large\selectfont}}
\makeatother

\theoremstyle{plain}
\newtheorem{theorem}{Theorem}[section]
\newtheorem{lemma}[theorem]{Lemma}

\newtheorem{corollary}[theorem]{Corollary}

\theoremstyle{definition}

\theoremstyle{remark}

\numberwithin{equation}{section}
\allowdisplaybreaks[1]

\hypersetup{
  pdftitle={Explicit Residues Modulo 8 for Overpartitions with Restricted Odd Differences},
  pdfauthor={Li Zhang and Liang Jin},
  pdfkeywords={Overpartitions, congruences, theta function dissections, perfect squares}
}

\begin{document}
\begin{center}
  {\large\bfseries Explicit Residues Modulo $8$ for Overpartitions\\
  with Restricted Odd Differences\par}
  \vspace{12pt}
  Li Zhang\textsuperscript{1} and Liang Jin\textsuperscript{2}\\[6pt]
  \textsuperscript{1,2}Department of Mathematics and Physics,\\
  Shijiazhuang Tiedao University, Shijiazhuang 050043, Hebei, P. R. China \\[6pt]
  Email: \textsuperscript{1}\texttt{zhangli\_math7@stdu.edu.cn},
  \textsuperscript{2}\texttt{j17641246737@163.com}
\end{center}
\footnotetext[1]{Corresponding author.}

\noindent\textbf{Abstract.}
Let $\overline{t}(n)$ denote the number of overpartitions of $n$ in which consecutive parts may differ by an odd integer only if the larger part is overlined, and the smallest part must be overlined if it is odd.
We determine the residue of $\overline{t}(12M^2n)$
modulo~$8$ for all positive integers $M$ and $n$.
For each fixed $M$, we characterize the arithmetic progressions
$an+b$ for which
$\overline{t}(12M^2(an+b))\equiv 0\pmod{8}$
for all $n\geq 0$.
In particular, this congruence holds for all $M\geq 1$ and
$n\geq 0$ if and only if none of $x^2$, $3x^2$, and $6x^2$
represents $b$ modulo~$a$.
We also establish five infinite families of congruences modulo~$8$
for square multiples of arithmetic progressions and derive
further congruences indexed by primes from explicit residue formulas.

\noindent {\bf Keywords}: Overpartitions, restricted odd differences,
congruences, theta function, quadratic residues

\noindent {\bf 2020 Mathematics Subject Classification}: Primary 05A17, Secondary 11P83

\section{Introduction}\label{sec-intro}
An overpartition of a nonnegative integer $n$ is a partition of $n$
in which the last occurrence of each distinct part may be overlined.
For the arithmetic properties of overpartitions, see, for example,
\cite{Corteel-Lovejoy-2004,Hirschhorn-Sellers-2005,Mahlburg-2004,Yao-Xia-2013}.

Bringmann, Dousse, Lovejoy and Mahlburg~\cite{Bringmann-Dousse-Lovejoy-2015}
introduced overpartitions with restricted odd differences.
Let $\overline{t}(n)$ denote the number of overpartitions of $n$ satisfying
(i) the difference between two consecutive parts may be odd only
if the larger of the two is overlined, and (ii) the smallest part
must be overlined if it is odd.

Throughout this paper, for each positive integer $k$, we write
\[
f_k:=(q^k;q^k)_\infty=\prod_{n=1}^{\infty}(1-q^{kn}).
\]
With the convention that $\overline{t}(0)=1$,
Bringmann et al.~\cite{Bringmann-Dousse-Lovejoy-2015} obtained the generating function
\begin{align*}
\sum_{n=0}^{\infty}\overline{t}(n)q^n=\frac{f_3}{f_1f_2}.
\end{align*}
They also proved that, for $n\geq1$,
$3\nmid\overline{t}(n)$ if and only if $n$ is a square.
Hirschhorn and Sellers~\cite[Theorem~1.2]{Hirschhorn-Sellers-2020}
proved that, for $n\geq1$, $\overline{t}(2n)$ is odd if and only if $n$ is a square coprime to~$3$. Chern and Hao~\cite{Chern-Hao-2019}
proved that
\begin{align*}
\overline{t}(96n+r)\equiv0\pmod{8}, \quad r\in\{4,36,52,68,84\}
\end{align*}
for every nonnegative integer $n$.
Lin et al.~\cite{Lin-Liu-Wang-2020} obtained two infinite families
of congruences modulo $5$ and $27$. More recently, the first
author~\cite{Zhang-2026} established several infinite families
of congruences modulo $16$, $32$, and $64$.

Our first theorem determines the residue of
$\overline{t}(12M^2n)$ modulo~$8$ in terms of $n$ and
the parity of $M$.
For an odd prime $p$, $\left(\frac{\cdot}{p}\right)$
denotes the Legendre symbol.

\begin{theorem}\label{thm-12m^2n}
Let $M$ be a positive integer. For every positive integer $n$, we have
\begin{align}\label{con-12m^2n-mod8}
\overline{t}(12M^2n)\equiv
\begin{cases}
2(-1)^{Mr}, & \text{if $n=r^2$},\\
4, & \text{if $n=6r^2$},\\
4, & \text{if $n=3r^2$ and $Mr$ is even},\\
0, & \text{otherwise}
\end{cases}\pmod{8},
\end{align}
where $r$ is a positive integer.

Let $p\geq5$ be a prime and let $j$ be an integer with $1\leq j\leq p-1$. For all $n\geq0$, we have
\begin{align}\label{conp}
\overline{t}\big(12M^2p(pn+j)\big)\equiv0\pmod{8}.
\end{align}
The congruence
\begin{align}\label{con12}
\overline{t}\big(12M^2(pn+j)\big)\equiv0\pmod{8}
\end{align}
holds for all $n\geq0$ if and only if $p\equiv\pm1\pmod{24}$
and $\left(\frac{j}{p}\right)=-1$.
\end{theorem}

\noindent\emph{Remark.}
It follows from \eqref{con-12m^2n-mod8} that, for every positive odd
integer $M$,
\[
\overline{t}(12M^2n)\equiv\overline{t}(12n)\pmod{8}
\qquad (n\geq 1).
\]
The restriction to odd $M$ is essential.
Indeed, for every positive even integer $M$,  \eqref{con-12m^2n-mod8} gives
$\overline{t}(36M^2)\equiv 4\pmod{8}$,  whereas $\overline{t}(36)\equiv 0\pmod{8}$.

We now give a necessary and sufficient
condition for $\overline{t}(12M^2(an+b))\equiv0\pmod{8}$
to hold for all $n\geq0$. For each positive integer $M$, put
\begin{align}\label{cm}
c_M=
\begin{cases}
12, & \text{if $M$ is odd},\\
3, & \text{if $M$ is even}.
\end{cases}
\end{align}

\begin{theorem}\label{thm-local}
Let $a$ and $b$ be positive integers. For a fixed positive integer $M$,
the congruence
\begin{align}\label{local}
\overline{t}\big(12M^2(an+b)\big)\equiv0\pmod{8}
\end{align}
holds for all nonnegative integers $n$ if and only if
none of the congruences
\[
dx^2\equiv b\pmod a,\qquad d\in\{1,6,c_M\},
\]
has an integer solution.

Moreover, \eqref{local} holds for all $M\geq1$ and $n\geq0$ if and
only if $dx^2\equiv b\pmod a$ has no integer solution for any
$d\in\{1,3,6\}$.
\end{theorem}

The first author~\cite[Eq.~(8.4)]{Zhang-2026}
proved that
$\overline{t}(36n+30)\equiv0\pmod{8}$.
The following theorem extends this congruence to
arbitrary square multiples of $36n+30$ and gives
four further families of congruences.

\begin{theorem}\label{thm-powers}
Let \(n\) be a nonnegative integer, and let \(M\) be a positive integer. Then
\begin{align}
\overline{t}\big(M^2(36n+24)\big)&\equiv0\pmod{8},\label{uniform}\\[4pt]
\overline{t}\big(M^2(36n+30)\big)&\equiv0\pmod{8},\label{con-36n+30}\\[4pt]
\overline{t}\big(M^2(96n+60)\big)&\equiv0\pmod{8},\label{con-96n+60}\\[4pt]
\overline{t}\big(M^2(216n+180)\big)&\equiv0\pmod{8},\label{con-216n+180}\\[4pt]
\overline{t}\big(M^2(216n+198)\big)&\equiv0\pmod{8}.\label{con-216n+198}
\end{align}
\end{theorem}

As applications of Theorem~\ref{thm-12m^2n}, we obtain two further
residue formulas modulo $8$. We first consider the progression
$24n+12$.

\begin{theorem}\label{thm-24n+12}
Let $M$ be a positive odd integer. For every nonnegative integer $n$, we have
\begin{align}\label{res24}
\overline{t}\big(M^2(24n+12)\big)\equiv
\begin{cases}
6, & \text{if $2n+1$ is a perfect square},\\
0, & \text{otherwise}
\end{cases}\pmod{8}.
\end{align}
Let $p$ be an odd prime and let $j$ be an integer with $1\leq j\leq p-1$. For all $n\geq0$, we have
\begin{align}\label{val24}
\overline{t}\big(M^2(24p^2n+24pj+12p^2)\big)\equiv0\pmod{8}.
\end{align}
The congruence
\begin{align}\label{leg24}
\overline{t}\big(M^2(24pn+24j+12)\big)\equiv0\pmod{8}
\end{align}
holds for all $n\geq0$ if and only if $\left(\frac{2j+1}{p}\right)=-1$.
\end{theorem}

For the progressions $720n+144$ and $720n+576$, a similar
residue formula holds for every positive integer $M$.

\begin{theorem}\label{thm-720}
Let $M$ be a positive integer and let $a\in\{1,4\}$.
For every nonnegative integer $n$, we have
\begin{align}\label{res720}
\overline{t}\big(M^2(720n+144a)\big)\equiv
\begin{cases}
4, & \text{if $5n+a$ is a perfect square},\\
0, & \text{otherwise}
\end{cases}\pmod{8}.
\end{align}
Let $p\neq5$ be an odd prime and let $j$ be an integer with $1\leq j\leq p-1$.
For all $n\geq0$, we have
\begin{align}\label{val720}
\overline{t}\big(M^2(720p^2n+720pj+144ap^2)\big)\equiv0\pmod{8}.
\end{align}
The congruence
\begin{align}\label{leg720}
\overline{t}\big(M^2(720pn+720j+144a)\big)\equiv0\pmod{8}
\end{align}
holds for all $n\geq0$ if and only if $\left(\frac{5j+a}{p}\right)=-1$.
\end{theorem}

The remainder of this paper is organized as follows.
Section~\ref{sec-pre} contains the preliminary identities.
In Section~\ref{sec-main} we prove Theorems~\ref{thm-12m^2n} and~\ref{thm-local} and count the occurrences of each residue.
The remaining proofs
are given in Sections~\ref{sec-powers} and~\ref{sec-ap}.

\section{Preliminaries}\label{sec-pre}
For integers \(d\geq2\) and \(0\leq r<d\), define the coefficient
extraction operator \(\mathcal H_{d,r}\) by
\[
\mathcal H_{d,r}\left(\sum_{n\geq0}a(n)q^n\right)
:=\sum_{n\geq0}a(dn+r)q^n.
\]
Throughout this paper, all congruences between power series
are understood coefficientwise.

Recall that Ramanujan's theta functions $\varphi(q)$ and $\psi(q)$
are given by
\begin{align}
\varphi(q)&:=\sum_{n=-\infty}^{\infty}q^{n^2} = \frac{f_2^5}{f_1^2f_4^2},\label{varphi-def} \\[5pt]
\psi(q)&:=\sum_{n=0}^{\infty}q^{n(n+1)/2} = \frac{f_2^2}{f_1}. \label{psi-def}
\end{align}
Replacing $q$ by $-q$  in \eqref{varphi-def}  and \eqref{psi-def}  gives
\begin{align}
\varphi(-q)& := \sum_{n=-\infty}^{\infty}(-1)^n q^{n^2} = \frac{f_1^2}{f_2},\label{varphi-q-def} \\[5pt]
\psi(-q) & := \sum_{n=-\infty}^{\infty} (-1)^n q^{2n^2-n}
   = \frac{f_1f_4}{f_2}.  \label{psi-q-def}
\end{align}

\begin{lemma}\label{lem-red}
For positive integers $k$ and $s$,
\begin{align}\label{red}
f_k^{2^s}\equiv f_{2k}^{2^{s-1}}\pmod{2^s}.
\end{align}
\end{lemma}
\begin{proof}
Clearly, $f_k^2\equiv f_{2k}\pmod{2}$.
Since $A\equiv B\pmod{2^s}$ implies
$A^2\equiv B^2\pmod{2^{s+1}}$ for $s\geq1$,
\eqref{red} follows by induction on $s$.
\end{proof}

\begin{lemma}\label{lem-three}
The following $3$-dissection identities hold.
\begin{align}
\psi(q)&=B(q^3)+q\psi(q^9),\label{psi3}\\[5pt]
\varphi(-q^2)&=\varphi(-q^{18})+2q^2D(q^3),\label{phi3}
\end{align}
where
\[
B(q)=\sum_{n=-\infty}^{\infty}q^{n(3n+1)/2},
\qquad
D(q)=\sum_{\substack{n\geq1\\3\nmid n}}(-1)^nq^{2(n^2-1)/3}.
\]
\end{lemma}
\begin{proof}
Separating the terms in $\psi(q)$ according as $n\equiv0,1$ or
$2\pmod{3}$, we obtain
\begin{align*}
\psi(q)
&=\sum_{n\geq0}q^{3n(3n+1)/2}
+q\sum_{n\geq0}q^{9n(n+1)/2}
+\sum_{n\geq1}q^{3n(3n-1)/2}\\
&=B(q^3)+q\psi(q^9).
\end{align*}
Similarly, separating the terms in $\varphi(-q^2)$ according as
$3\mid n$ or $3\nmid n$ yields \eqref{phi3}.
\end{proof}

The following lemma is the key to the proofs of
Theorems~\ref{thm-12m^2n} and~\ref{thm-powers}.

\begin{lemma}\label{lem-theta}
We have
\begin{align}\label{theta}
\sum_{n\geq0}\overline{t}(12n)q^n
\equiv1+2\sum_{r\geq1}(-1)^rq^{r^2}
+4\sum_{r\geq1}\big(q^{6r^2}+q^{12r^2}\big)\pmod{8}.
\end{align}
In particular, if $n$ is a positive integer not of the form
$r^2$, $3r^2$ or $6r^2$, then
\begin{align}\label{aux-zero}
\overline{t}(12M^2n)\equiv0\pmod{8}
\end{align}
for every positive integer $M$.
\end{lemma}
\begin{proof}
Reducing the congruence in \cite[Eq.~(7.1)]{Zhang-2026} modulo $8$,
then using  Lemma~\ref{lem-red} and  \eqref{varphi-q-def}, we obtain
\begin{align}\label{theta-prod}
\sum_{n\geq0}\overline{t}(12n)q^n
&\equiv\frac{f_1^2f_3^8}{f_2f_{12}^2}
\equiv\frac{f_1^2}{f_2}\left(\frac{f_6^2}{f_{12}}\right)^2
=\varphi(-q)\varphi(-q^6)^2\pmod{8}.
\end{align}
Since
\[
\left(\sum_{r\geq1}(-1)^rq^{6r^2}\right)^2
\equiv\sum_{r\geq1}q^{12r^2}\pmod{2},
\]
we have
\begin{align*}
\varphi(-q^6)^2
&=\left(1+2\sum_{r\geq1}(-1)^rq^{6r^2}\right)^2
\equiv1+4\sum_{r\geq1}\big(q^{6r^2}+q^{12r^2}\big)\pmod{8}.
\end{align*}
Substituting this into \eqref{theta-prod} gives \eqref{theta}.

Suppose that $\overline{t}(12M^2n)\not\equiv 0\pmod{8}$.
By comparing the coefficients of $q^{M^2n}$ in \eqref{theta}
and noting that $12r^2=3(2r)^2$, we deduce that
\[
M^2n=ds^2
\]
for some $d\in\{1,3,6\}$ and some positive integer $s$.
Since $d$ is squarefree, we have $M\mid s$, and hence
\[
n=d\left(\frac{s}{M}\right)^2.
\]
Hence \eqref{aux-zero} follows.
\end{proof}

\section{Proofs of Theorems~\ref{thm-12m^2n} and~\ref{thm-local}}\label{sec-main}

We first establish \eqref{con-12m^2n-mod8} and \eqref{conp}.

\begin{proof}
Comparing the coefficients of $q^n$ in \eqref{theta}, we obtain,
for $n\geq1$,
\begin{align}\label{base12}
\overline{t}(12n)\equiv
\begin{cases}
2(-1)^r, & \text{if $n=r^2$},\\
4, & \text{if $n=6r^2$ or $n=12r^2$},\\
0, & \text{otherwise}
\end{cases}\pmod{8}.
\end{align}
Here $r$ is a positive integer, and the three forms $r^2$, $6r^2$ and $12r^2$ have distinct
squarefree parts.

We now replace $n$ by $M^2n$ in \eqref{base12}.
Let $d\in\{1,3,6\}$ and let $s$ be a positive integer.
Since $d$ is squarefree, $M^2n=ds^2$ implies $M\mid s$.
Thus $M^2n=ds^2$ if and only if $n=dr^2$ and $s=Mr$
for some positive integer $r$.

In particular, $M^2n=12s^2=3(2s)^2$ for some positive integer $s$
if and only if $n=3r^2$ for some positive integer $r$ with $Mr$ even,
in which case $Mr=2s$. This proves \eqref{con-12m^2n-mod8}.

Since $p\geq5$ and $1\leq j\leq p-1$, the integer $p(pn+j)$
is divisible by $p$ exactly once for every $n\geq0$. Hence it cannot
be of the form $r^2$, $3r^2$ or $6r^2$. Thus \eqref{conp} follows
from \eqref{con-12m^2n-mod8}.
\end{proof}

We next prove Theorem~\ref{thm-local} and then apply it to the
progression $pn+j$ to complete the proof of Theorem~\ref{thm-12m^2n}.

\begin{proof}[Proof of Theorem~\ref{thm-local}]
By \eqref{con-12m^2n-mod8} and \eqref{cm}, for $m\geq1$, we have
\begin{align}\label{support}
\overline{t}(12M^2m)\not\equiv0\pmod{8}
\quad\Longleftrightarrow\quad
m=dr^2
\end{align}
for some $d\in\{1,6,c_M\}$ and some positive integer $r$.

It follows from \eqref{support} that \eqref{local} fails
for some $n\geq0$ if and only if the congruence
\[
dx^2\equiv b\pmod a
\]
is soluble for some $d\in\{1,6,c_M\}$. Indeed, given a
solution $x_0$, we may choose $r=x_0+ka$ with $k$
sufficiently large so that $n=(dr^2-b)/a$ is a
nonnegative integer. This proves the first assertion.

For the second assertion, necessity follows by taking $M=2$,
since $c_2=3$. Conversely, since $12x^2=3(2x)^2$,
the insolubility of $3x^2\equiv b\pmod a$ implies that of
$12x^2\equiv b\pmod a$. Sufficiency now follows
from the first assertion.
\end{proof}

\begin{proof}[Completion of the proof of Theorem~\ref{thm-12m^2n}]
By Theorem~\ref{thm-local} with $a=p$ and $b=j$,
\eqref{con12} holds for all $n\geq0$ if and only if
$\big(\frac{dj}{p}\big)=-1$ for each $d\in\{1,6,c_M\}$.
Since $\big(\frac{c_M}{p}\big)=\big(\frac{3}{p}\big)$,
this is equivalent to
\[
\left(\frac{2}{p}\right)=\left(\frac{3}{p}\right)=1
\quad\text{and}\quad
\left(\frac{j}{p}\right)=-1.
\]
By quadratic reciprocity and its supplements,
this is equivalent to $p\equiv\pm1\pmod{24}$ and
$\big(\frac{j}{p}\big)=-1$, as desired.
\end{proof}

We now determine the distribution of the residues of
$\overline{t}(12M^2n)$ modulo $8$.
For a positive integer $M$, a real number $X\geq1$, and
$j\in\{0,1,\ldots,7\}$, let
\[
N_j(X;M)
=\#\{1\leq n\leq X:
\overline{t}(12M^2n)\equiv j\pmod{8}\}.
\]

\begin{corollary}
With the above notation, put
\[
A=\left\lfloor\sqrt{X}\right\rfloor,\qquad
B=\left\lfloor\frac{\sqrt{X}}{2}\right\rfloor,\qquad
C=\left\lfloor\sqrt{\frac{X}{6}}\right\rfloor
+\left\lfloor\sqrt{\frac{X}{c_M}}\right\rfloor,
\]
where $c_M$ is defined by \eqref{cm}. Then
\begin{equation}\label{count}
\bigl(N_2(X;M),N_6(X;M)\bigr)
=
\begin{cases}
(B,A-B), & \text{if $M$ is odd},\\
(A,0),   & \text{if $M$ is even},
\end{cases}
\end{equation}
and
\[
N_4(X;M)=C,\qquad
N_0(X;M)=\lfloor X\rfloor-A-C.
\]
Moreover, $N_j(X;M)=0$ for all odd $j$.

In particular, as $X\to\infty$,
\begin{equation}\label{asymptotic}
\#\{1\leq n\leq X:8\nmid\overline{t}(12M^2n)\}
=\left(1+\frac{1}{\sqrt{6}}+\frac{1}{\sqrt{c_M}}\right)
\sqrt{X}+O(1).
\end{equation}
Consequently, for each fixed positive integer $M$,
the set of positive integers $n$ for which
$8\mid\overline{t}(12M^2n)$ has natural density $1$.
\end{corollary}

\begin{proof}
By \eqref{support}, the positive integers $n$ for which
$\overline{t}(12M^2n)\not\equiv0\pmod{8}$
fall into three pairwise disjoint classes,
namely $r^2$, $6r^2$, and $c_Mr^2$, where $r\geq1$.
By \eqref{con-12m^2n-mod8}, the latter two contribute $C$ terms
of residue $4$. Among the $A$ squares not exceeding $X$,
exactly $B$ have even square roots. Thus \eqref{count}
follows immediately from \eqref{con-12m^2n-mod8}, as do the remaining
counting formulas.

Since
\[
\#\{1\leq n\leq X:8\nmid\overline{t}(12M^2n)\}=A+C,
\]
the asymptotic formula \eqref{asymptotic} follows from  the estimate
$\lfloor y\rfloor=y+O(1)$.
 Moreover, in view of $N_0(X; M)=\lfloor X\rfloor -A-C$
and the fact that $A+C=O(\sqrt{X})$, we conclude that
\[
\lim_{X\to\infty}\frac{N_0(X;M)}{X}=1.
\]
\end{proof}

\section{Proof of Theorem~\ref{thm-powers}}\label{sec-powers}
To prove \eqref{con-36n+30} and \eqref{con-216n+198},
we first establish the following congruences for $\overline{t}(12n+6)$.

\begin{lemma}\label{thm-nine}
Let $\alpha$ and $n$ be nonnegative integers. Then
\begin{align}\label{odd-nine}
\overline{t}\big(9^\alpha(12n+6)\big)
\equiv(-1)^\alpha\overline{t}(12n+6)\pmod{8}.
\end{align}
\end{lemma}
\begin{proof}
By \cite[Eq.~(8.2)]{Zhang-2026} and Lemma~\ref{lem-red}, we obtain
\begin{align}\label{gf-12n+6-m8}
\sum_{n\geq0}\overline{t}(12n+6)q^n
&\equiv 2\frac{f_{12}}{f_3}\frac{f_1f_2^3}{f_4}
+12q\frac{f_3^2f_{12}^3}{f_6}\frac{f_4}{f_2^2}\pmod{16} \nonumber \\[5pt]
&\equiv 2\frac{f_1f_4}{f_2}\frac{f_6^2}{f_3}\frac{f_6^2}{f_{12}}
+4q\frac{f_{24}^2}{f_{12}}\pmod{8}.
\end{align}
By \eqref{psi-def}, \eqref{varphi-q-def}, and \eqref{psi-q-def},  we find
\begin{align}\label{gf-12n+6-m8-raf}
\sum_{n\geq0}\overline{t}(12n+6)q^n
\equiv2\psi(-q)\psi(q^3)\varphi(-q^6)
+4q\psi(q^{12})\pmod{8}.
\end{align}
Replacing $q$ by $-q$ in \eqref{psi3} gives
\[
\psi(-q)=B(-q^3)-q\psi(-q^9).
\]
Substituting this into \eqref{gf-12n+6-m8-raf} and applying $\mathcal H_{3,1}$,
we derive
\begin{align}\label{gf-36n+18-mod8}
\sum_{n\geq0}\overline{t}(36n+18)q^n
\equiv-2\psi(-q^3)\psi(q)\varphi(-q^2)
+4\psi(q^4)\pmod{8}.
\end{align}
By \eqref{psi3} and \eqref{phi3}, we have
\begin{align}
\mathcal H_{3,1}\big(\psi(q)\varphi(-q^2)\big)
&=\psi(q^3)\varphi(-q^6), \label{36n+18-t1-h31}  \\
\mathcal H_{3,1}\big(\psi(q^4)\big)&=q\psi(q^{12}). \label{36n+18-t2-h31}
\end{align}
Applying $\mathcal H_{3,1}$ to \eqref{gf-36n+18-mod8} and using \eqref{36n+18-t1-h31} and  \eqref{36n+18-t2-h31}, we obtain
\begin{align}\label{gf-108n+54-mod8}
\sum_{n\geq0}\overline{t}(108n+54)q^n
&\equiv-2\psi(-q)\psi(q^3)\varphi(-q^6)
+4q\psi(q^{12}) \pmod{8}.
\end{align}
Adding \eqref{gf-12n+6-m8-raf} and \eqref{gf-108n+54-mod8}
and comparing coefficients of $q^n$, we obtain
\begin{align}\label{nine-step}
\overline{t}\big(9(12n+6)\big)\equiv-\overline{t}(12n+6)\pmod{8}.
\end{align}
Since $9(12n+6)=12(9n+4)+6$, iterating \eqref{nine-step}
yields \eqref{odd-nine}.
\end{proof}

\noindent\emph{Remark.}
The first author~\cite[Eq.~(7.10)]{Zhang-2026} proved that
\[
\overline{t}(9^\alpha\cdot12n)\equiv\overline{t}(12n)\pmod{16}.
\]
Considering separately the cases where $n$ is even
and odd, we deduce from this congruence and
\eqref{odd-nine} that
\begin{align}\label{nine}
\overline{t}(9^\alpha\cdot6n)\equiv(-1)^{\alpha n}\overline{t}(6n)\pmod{8}
\end{align}
for all nonnegative integers $\alpha$ and $n$.

\begin{lemma}\label{lem-odd}
For every nonnegative integer $n$,
\begin{align}
\overline{t}(36n+30)&\equiv0\pmod{8},\label{base30}\\[4pt]
\overline{t}(216n+198)&\equiv0\pmod{8}.\label{base198}
\end{align}
\end{lemma}
\begin{proof}
By \eqref{psi3}, the right-hand side of \eqref{gf-12n+6-m8-raf} contains
no terms of the form $q^{3n+2}$. Hence \eqref{base30} follows
immediately. This congruence also follows from
\cite[Eq.~(8.4)]{Zhang-2026}.

Substituting \eqref{psi3} and \eqref{phi3} into \eqref{gf-36n+18-mod8}
and applying $\mathcal H_{3,2}$, we obtain
\begin{align}\label{gf-108n+90}
\sum_{n\geq0}\overline{t}(108n+90)q^n
\equiv-4\psi(-q)B(q)D(q)\pmod{8}.
\end{align}
By Euler's pentagonal number theorem,
\[
B(q)\equiv\sum_{n=-\infty}^{\infty}(-1)^nq^{n(3n+1)/2}
=f_1\pmod{2}.
\]
It follows from \eqref{psi-q-def} and Lemma~\ref{lem-red} that
\[
\psi(-q)B(q)\equiv\frac{f_1^2f_4}{f_2}\equiv f_4\pmod{2}.
\]
Thus \eqref{gf-108n+90} reduces to
\[
\sum_{n\geq0}\overline{t}(108n+90)q^n
\equiv4f_4D(q)\pmod{8}.
\]
Since $f_4D(q)$ contains only even powers of $q$, applying
$\mathcal H_{2,1}$ yields \eqref{base198}.
\end{proof}

\begin{proof}[Proof of Theorem~\ref{thm-powers}]
We first prove \eqref{uniform}, \eqref{con-96n+60} and
\eqref{con-216n+180}. Note that
\begin{align*}
36n+24&=12(3n+2),\\
96n+60&=12(8n+5),\\
216n+180&=12\cdot3(6n+5).
\end{align*}
Since $r^2\equiv0,1\pmod{3}$, neither $3n+2$ nor $6n+5$
is a perfect square. Moreover, $3(6n+5)$ is odd and divisible
by $3$ exactly once. Hence neither $3n+2$ nor $3(6n+5)$ is of
the form $r^2$, $3r^2$ or $6r^2$.
Since $r^2\equiv0,1,4\pmod{8}$, none of
$r^2$, $3r^2$, and $6r^2$ is congruent to
$5$ modulo~$8$.
Thus \eqref{uniform}, \eqref{con-96n+60} and
\eqref{con-216n+180} follow from \eqref{aux-zero}.

We next prove \eqref{con-36n+30} and \eqref{con-216n+198}.
If $M=2m$, then
\begin{align*}
M^2(36n+30)&=12m^2(12n+10),\\
M^2(216n+198)&=12m^2(72n+66).
\end{align*}
Since $12n+10\equiv2\pmod{4}$, $3\nmid(12n+10)$, and
$72n+66\equiv2\pmod{8}$, neither $12n+10$ nor $72n+66$ is of
the form $r^2$, $3r^2$ or $6r^2$. Applying \eqref{aux-zero}
gives the desired congruences for even $M$.

Finally, let $M$ be odd. Write $M=3^\alpha m$, where $\alpha$
is a nonnegative integer and $m$ is a positive integer with
$\gcd(m,6)=1$. Since $m^2\equiv1\pmod{24}$, the numbers
\[
N_1=m^2n+\frac{5(m^2-1)}{6},\qquad
N_2=m^2n+\frac{11(m^2-1)}{12}
\]
are nonnegative integers satisfying
\begin{align*}
36N_1+30&=m^2(36n+30),\\
216N_2+198&=m^2(216n+198).
\end{align*}
Replacing $n$ by $N_1$ and $N_2$ in \eqref{base30} and
\eqref{base198}, respectively, and applying \eqref{odd-nine},
we obtain
\begin{align*}
\overline{t}\big(M^2(36n+30)\big)
&\equiv(-1)^\alpha\overline{t}(36N_1+30)\equiv0\pmod{8},\\
\overline{t}\big(M^2(216n+198)\big)
&\equiv(-1)^\alpha\overline{t}(216N_2+198)\equiv0\pmod{8}.
\end{align*}
This completes the proof of Theorem~\ref{thm-powers}.
\end{proof}

\section{Proofs of Theorems~\ref{thm-24n+12} and~\ref{thm-720}}\label{sec-ap}

\begin{proof}[Proof of Theorem~\ref{thm-24n+12}]
Replacing $n$ by $2n+1$ in \eqref{con-12m^2n-mod8} and noting that
both $M$ and $2n+1$ are odd, we immediately obtain
\eqref{res24}.

To prove \eqref{val24}, put
$N=p^2n+pj+(p^2-1)/2$. Since $p\nmid 2j$, the integer
\[
2N+1=p^2(2n+1)+2pj
\]
is divisible by $p$ exactly once and hence cannot be a
perfect square. Substituting $N$ for $n$ in \eqref{res24} now yields
\eqref{val24}.

Finally, if $\big(\frac{2j+1}{p}\big)=-1$, then
$2pn+2j+1$ cannot be a perfect square.
Thus \eqref{leg24} follows from \eqref{res24}.
Conversely, if $\big(\frac{2j+1}{p}\big)\neq-1$,
then $x^2\equiv2j+1\pmod p$ has an integer solution. Since $p$ is odd,
we may choose a sufficiently large positive odd solution $x$.
Then $n=(x^2-2j-1)/(2p)$ is a nonnegative integer for which
$2pn+2j+1=x^2$. Hence \eqref{leg24} fails by \eqref{res24}.
This completes the proof.
\end{proof}

\begin{proof}[Proof of Theorem~\ref{thm-720}]
Let $N$ be a positive integer with $N\equiv\pm1\pmod{5}$.
We first show that
\begin{equation}\label{test144}
\overline{t}(144M^2N)\equiv
\begin{cases}
4, & \text{if $N$ is a perfect square},\\
0, & \text{otherwise}
\end{cases}
\pmod{8}.
\end{equation}
Since $12N\equiv\pm2\pmod{5}$ and $6\equiv1\pmod{5}$,
$12N$ is neither a square nor six times a square.
Moreover, $12N=3r^2$ holds for some positive integer $r$ if and
only if $N$ is a perfect square, in which case $r$ is even.
Thus \eqref{test144} follows from \eqref{con-12m^2n-mod8} upon replacing
$n$ by $12N$.
Taking $N=5n+a$ in \eqref{test144} yields \eqref{res720}.

Since $p\neq5$ is an odd prime, $p^2\equiv\pm1\pmod{5}$.
Putting $N=p^2(5n+a)+5pj$, we have
\[
N\equiv\pm1\pmod{5},\qquad p\mid N,\qquad p^2\nmid N.
\]
Hence $N$ is not a perfect square, and \eqref{val720}
follows from \eqref{test144}.

Finally, if $\big(\frac{5j+a}{p}\big)=-1$, then
$5pn+5j+a$ cannot be a perfect square.
Thus \eqref{leg720} follows from \eqref{res720}.
Conversely, suppose that $\big(\frac{5j+a}{p}\big)\neq-1$.
Since $a\in\{1,4\}$, both congruences
\[
x^2\equiv5j+a\pmod p,\qquad x^2\equiv a\pmod{5}
\]
have integer solutions. As $p\neq5$, the Chinese remainder theorem
allows us to choose a sufficiently large positive integer $x$
satisfying both congruences. Then $n=(x^2-5j-a)/(5p)$ is a
nonnegative integer for which $5pn+5j+a=x^2$.
Hence \eqref{leg720} fails for this $n$ by \eqref{res720}.
This completes the proof.
\end{proof}

\vspace{.3cm}
{\noindent \bf Acknowledgments.}
This work was supported by the National Natural Science Foundation of China (Grant No. 11901403) and the Fundamental Research Funds for Shijiazhuang Tiedao University (Grant No. ZQK202610).

\vspace{.1cm}
{\noindent \bf Data Availability.}
No data were generated or analyzed in this study.

\vspace{.1cm}
{\noindent \bf Conflicts of Interest.}
The authors declare no conflict of interest.

\vspace{.1cm}
{\noindent \bf Declaration of Generative AI Use.}
During the preparation of this manuscript, the authors used generative AI tools to assist
in exploring possible approaches, checking technical details, and improving the exposition.
All mathematical arguments, computations, proofs, and results were independently verified
by the authors. The authors take full responsibility for the content of the manuscript.


\begin{thebibliography}{99}
\bibitem{Bringmann-Dousse-Lovejoy-2015}
K. Bringmann, J. Dousse, J. Lovejoy, K. Mahlburg,
Overpartitions with restricted odd differences,
Electron. J. Combin., 22(3) (2015), \#P3.17.

\bibitem{Chern-Hao-2019}
S. Chern, L.-J. Hao, Congruences for two restricted
overpartitions, Proc. Math. Sci., 129 (2019), Article 31.

\bibitem{Corteel-Lovejoy-2004}
S. Corteel, J. Lovejoy, Overpartitions,
Trans. Amer. Math. Soc., 356 (2004), 1623--1635.

\bibitem{Hirschhorn-Sellers-2005}
M.D. Hirschhorn, J.A. Sellers, Arithmetic relations
for overpartitions,
J. Combin. Math. Combin. Comput., 53 (2005), 65--73.

\bibitem{Hirschhorn-Sellers-2020}
M.D. Hirschhorn, J.A. Sellers, Congruences for
overpartitions with restricted odd differences,
Ramanujan J., 53 (2020), 167--180.

\bibitem{Lin-Liu-Wang-2020}
B.L.S. Lin, J. Liu, A.Y.Z. Wang, J.J. Xiao,
Infinite families of congruences for overpartitions
with restricted odd differences,
Bull. Aust. Math. Soc., 102 (2020), 59--66.

\bibitem{Mahlburg-2004}
K. Mahlburg, The overpartition function modulo small
powers of $2$,
Discrete Math., 286 (2004), 263--267.

\bibitem{Yao-Xia-2013}
O.X.M. Yao, E.X.W. Xia, New Ramanujan-like congruences
modulo powers of $2$ and $3$ for overpartitions,
J. Number Theory, 133 (2013), 1932--1949.

\bibitem{Zhang-2026}
L. Zhang, Infinite families of congruences modulo
$16$, $32$ and $64$ for overpartitions with restricted
odd differences,
Ramanujan J., 70 (2026), Article 21.
\end{thebibliography}
\end{document}